\documentclass[preprint,11pt,numbers]{elsarticle}
\usepackage[T1]{fontenc}
\usepackage{lmodern}
\usepackage{amsmath,amssymb,amsthm}
\usepackage{xcolor}
\usepackage{microtype}
\usepackage[hidelinks]{hyperref}

\newtheorem{theorem}{Theorem}[section]
\newtheorem{lemma}[theorem]{Lemma}
\newtheorem{corollary}[theorem]{Corollary}
\newtheorem{claim}[theorem]{Claim}
\DeclareMathOperator{\AR}{AR}
\DeclareMathOperator{\ex}{ex}
\newcommand{\artdoi}[1]{\href{https://doi.org/#1}{\nolinkurl{#1}}}
\numberwithin{equation}{section}
\hypersetup{pdftitle={Exact Anti-Ramsey Numbers for kP4 and tP2 via Matchings},
  pdfauthor={Ali Ghalavand and Duo-Lei Wang}}
\journal{European Journal of Combinatorics}
\begin{document}
\begin{frontmatter}
\title{Exact Anti-Ramsey Numbers for \(kP_4\cup tP_2\) via Matchings}
\author[himis]{Ali Ghalavand\corref{cor}}
\ead{alighalavand@himis-sz.cn}
\author[cuhksz]{Duo-Lei Wang}
\ead{duoleiwang@link.cuhk.edu.cn}
\cortext[cor]{Corresponding author.}
\address[himis]{Hetao Institute of Mathematics and Interdisciplinary Sciences (HIMIS),
Shenzhen 518000, Guangdong, P. R. China}
\address[cuhksz]{School of Science and Engineering, The Chinese University of Hong Kong, Shenzhen,
Shenzhen 518172, Guangdong, P. R. China}

\begin{abstract}
The anti-Ramsey number \(\AR(n,F)\) is the maximum number of colors in an
edge-coloring of the complete graph \(K_n\) with no copy of \(F\)
whose edges have pairwise distinct colors. Let \(P_a\) denote the
path on \(a\) vertices, and let \(bF\) denote the disjoint union of
\(b\) copies of \(F\). For all integers \(k,t\ge1\) and \(n\ge4k+2t\), we prove
that \(\AR(n,kP_4\cup tP_2)=\AR(n,(2k+t)P_2)\). This confirms a recent conjecture that, for \(t\ge1\), deleting any
subset of the middle edges of the \(P_4\) components of
\(kP_4\cup tP_2\) preserves its anti-Ramsey number. For \(k\ge2\) and \(n\ge4k\), we also show
that
\[
  \AR(n,kP_4)=\max\left\{
    \binom{4k-2}{2}+1,\,
    (2k-2)n-\binom{2k-1}{2}+1
  \right\}.
\]
Thus, for \(k\ge2\), deleting any nonempty set of middle edges from
\(kP_4\) preserves its anti-Ramsey number exactly when \(n\ge5k-1\).
Together with the known anti-Ramsey numbers for \(P_4\) and matchings,
these results determine \(\AR(n,kP_4\cup tP_2)\) for all nonnegative
integers \(k,t\) with \(k+t\ge1\) and all \(n\ge4k+2t\).
\end{abstract}

\end{frontmatter}

\section{Introduction}

All graphs are finite, simple, and undirected. A subgraph of an
edge-colored graph is \emph{rainbow} if its edges have pairwise
distinct colors. Write \(K_n\) for the complete graph on \(n\)
vertices. For a graph \(F\) with at most \(n\) vertices, the anti-Ramsey number
\(\AR(n,F)\) is the maximum number of colors in an edge-coloring of
\(K_n\) containing no rainbow copy of \(F\). If every edge-coloring
of \(K_n\) contains a rainbow copy of \(F\), we set \(\AR(n,F)=0\).
Erd\H{o}s, Simonovits, and S\'os introduced this parameter
\cite{erdos-simonovits-sos}. Some authors use the minimum number of
colors that guarantees a rainbow copy of \(F\) in every edge-coloring
of \(K_n\) using at least that many colors. This minimum equals
\(\AR(n,F)+1\), so we subtract one when stating results from papers
that use this convention.
Write \(P_a\) for the path on \(a\) vertices and \(bF\) for the
disjoint union of \(b\) copies of \(F\), with \(0F\) denoting the
empty graph. Unions of graphs in expressions such as \(kP_4\cup tP_2\)
are vertex-disjoint.

If \(F_1\) is a subgraph of \(F_2\), every coloring that avoids a
rainbow \(F_1\) also avoids a rainbow \(F_2\). In particular, deleting
the middle edge of each \(P_4\) in \(kP_4\cup tP_2\) leaves a matching
of size \(2k+t\), so
\begin{equation}\label{eq:monotonicity}
  \AR(n,(2k+t)P_2)\le \AR(n,kP_4\cup tP_2).
\end{equation}
Every forest obtained by deleting a subset of these middle edges
contains the matching and is a subgraph of the original forest.
Thus equality in \eqref{eq:monotonicity} holds if and only if every
such deletion preserves the anti-Ramsey number.

Bialostocki, Gilboa, and Roditty proved that \(\AR(n,P_4\cup P_2)=n\)
for \(n\ge6\) \cite[Proposition~6.3]{small}. Gilboa and Roditty treated
\(P_4\cup tP_2\) for fixed \(t\ge2\) and sufficiently large \(n\)
\cite{small-components}. Jin, Jie, and Cao studied the full range
\(n\ge2t+4\) \cite{one-path}. Ghalavand, Jie, Jin, Li, and Pan
\cite{edge-deletion} corrected the formula in that range and established
equality in \eqref{eq:monotonicity} for \(k,t\ge1\) and \(n\ge4k+2t\)
whenever \(k=1\), \(n=4k+2t\), or both \(t\ge k+1\) and
\(n\ge8k+2t-4\). Ghalavand later extended the spanning result to
linear forests on at least six vertices in which every component has
even order and at least one component is an isolated edge \cite{spanning}.
{Fang, Gy\H{o}ri, Lu, and Xiao~\cite[Theorem~8]{fang} obtained bounds
differing by one for linear forests with at least two components, all of
even order, when \(n\) is sufficiently large. For \(k+t\ge2\),
their bounds and the matching formula give}
 \[
 \AR(n,(2k+t)P_2)
 \le \AR(n,kP_4\cup tP_2)
 \le \AR(n,(2k+t)P_2)+1
 \]
 for sufficiently large \(n\). Xie and Yuan~\cite{xie-yuan}
 {showed that the lower bound is attained for sufficiently large \(n\).}

{Related results are known for a matching together with paths of odd order.
He and Jin~\cite{he-jin} determined \(\AR(n,P_3\cup tP_2)\) for
\(n\ge2t+3\), and Jie and Jin~\cite{jie-jin-five} determined
\(\AR(n,P_5\cup tP_2)\) for \(n\ge2t+6\).
For \(kP_3\cup tP_2\) with \(k\ge2\), Jie, He, and Jin~\cite{jie-he-jin}
determined the nonspanning values for \(t\ge(k^2-k+4)/2\).
Jie and Jin~\cite{jie-jin-spanning} determined the spanning value for
\(t\ge(k^2-3k+4)/2\). Xu and Pan~\cite{xu-pan} studied the spanning
forest \(P_3\cup P_4\cup tP_2\).}

 Ghalavand, Jie, Jin, Li, and Pan
\cite[Theorem~1.2]{neutral} proved equality in \eqref{eq:monotonicity}
for \(k\ge t\ge2\) whenever
\[
  8k+2t-4\le n\le
  \frac{7k^2+8kt-t^2+23k-t-18}{2k-2t+2}.
\]
They conjectured that deleting any subset of the middle
edges preserves the anti-Ramsey number for every \(k,t\ge1\) and
\(n\ge4k+2t\) \cite[Section~3]{neutral}.

We prove equality in \eqref{eq:monotonicity} by induction on \(k\)
for all \(t\ge2\) simultaneously. For \(t=1\) and \(k\ge2\), we apply
the result with three isolated edges and examine the colors on their
six endpoints.

\begin{theorem}\label{thm:main}
For all integers \(k,t\ge1\) and \(n\ge4k+2t\),
\[
  \AR(n,kP_4\cup tP_2)=\AR(n,(2k+t)P_2).
\]
\end{theorem}

Schiermeyer \cite{schiermeyer} determined
\(\AR(n,mP_2)\) for \(n\ge3m+3\). Chen, Li, and Tu \cite{chen} and,
independently, Fujita, Kaneko, Schiermeyer, and Suzuki \cite{fujita}
determined the value for all \(n>2m\). Haas and Young \cite{haas}
{completed the determination of the spanning case} \(n=2m\), in which the matching is perfect.
{For \(m\ge3\) and \(n\ge2m\), these results give}
\begin{equation}\label{eq:matching}
	\AR(n,mP_2)=
	\begin{cases}
		\displaystyle \binom{2m-3}{2}+1,
		& n>2m,\quad 2n\le 5m-7,\\[6pt]
		\displaystyle (m-2)n-\binom{m-1}{2}+1,
		& n>2m,\quad 2n>5m-7,\\[10pt]
		\displaystyle (m-2)n-\binom{m-1}{2}+1,
		& n=2m,\quad 3\le m\le6,\\[6pt]
		\displaystyle \binom{2m-3}{2}+2,
		& n=2m,\quad m\ge7.
	\end{cases}
\end{equation}
For a single edge, \(\AR(n,P_2)=0\) for \(n\ge2\). For a
matching of size two, \(\AR(4,2P_2)=3\) and
\(\AR(n,2P_2)=1\) for \(n\ge5\) \cite[Lemma~3.1]{small}.

\begin{corollary}\label{cor:value}
Let \(F=kP_4\cup tP_2\), where \(k,t\ge1\), and let \(F'\) be
obtained from \(F\) by deleting any subset of the middle edges of its
\(P_4\) components. Then
\(\AR(n,F')=\AR(n,F)=\AR(n,(2k+t)P_2)\) for \(n\ge4k+2t\).
Their common value is given by \eqref{eq:matching} with \(m=2k+t\).
\end{corollary}

When \(t=0\) and \(k=1\), Bialostocki, Gilboa, and Roditty proved
that \(\AR(4,P_4)=3\) and \(\AR(n,P_4)=2\) for \(n\ge5\)
\cite[Proposition~3.2]{small}. For \(k\ge2\), Ghalavand, Jie, Jin, Li, and
Pan proved the spanning value \(\AR(4k,kP_4)=\binom{4k-2}{2}+1\), which is
strictly larger than \(\AR(4k,2kP_2)\)
\cite[Theorem~1.4]{edge-deletion}. For fixed \(k\ge2\), Xie and
Yuan's formula gives \(\AR(n,kP_4)=(2k-2)n-\binom{2k-1}{2}+1\) for sufficiently
large \(n\) \cite[Theorem~1.7]{xie-yuan}.

Our second result determines \(\AR(n,kP_4)\) for every \(k\ge2\) and
\(n\ge4k\). Two explicit colorings give the lower bound. For the
upper bound, we first treat \(k=2\), using Theorem~\ref{thm:main}
when \(n=8\) and the theorem of Jin and Li on vertex-disjoint rainbow
cycles \cite[Theorem~3.1]{jin-li-cycles} when \(n\ge9\). For \(k\ge3\),
we use Theorem~\ref{thm:main} to find a rainbow copy of
\((k-1)P_4\cup2P_2\). We then examine the colors on the four endpoints
of its two matching edges and bound the number of edges incident
with these endpoints in a representative graph.

\begin{theorem}\label{thm:no-edges}
	Let \(k\ge2\) and \(n\ge4k\) be integers. Then
	\[
	\AR(n,kP_4)=
	\begin{cases}
		\displaystyle \binom{4k-2}{2}+1,
		& 4k\le n\le 5k-2,\\[6pt]
		\displaystyle (2k-2)n-\binom{2k-1}{2}+1,
		& n\ge 5k-1.
	\end{cases}
	\]
\end{theorem}

Theorems~\ref{thm:main} and~\ref{thm:no-edges} also settle the
case \(t=0\) discussed by Ghalavand et al.\ \cite[Section~3]{neutral}.
They conjectured that deleting middle edges preserves the anti-Ramsey
number of \(kP_4\cup tP_2\) for \(t\ge1\) and suggested that this
property can fail when \(t=0\). We now determine exactly when it
fails.

Let \(k\ge2\) and \(n\ge4k\). Deleting the middle edges of \(s\)
of the \(k\) paths, where \(1\le s\le k\), leaves the forest
\((k-s)P_4\cup 2sP_2\). {When \(s=k\), this forest is the matching \(2kP_2\). When
\(s<k\), Theorem~\ref{thm:main} applies because \(k-s\ge1\) and
\(2(k-s)+2s=2k\). Thus in both cases}
\[
\AR(n,(k-s)P_4\cup 2sP_2)=\AR(n,2kP_2).
\]

It remains to compare \(\AR(n,2kP_2)\) with \(\AR(n,kP_4)\).
By \eqref{eq:matching} and Theorem~\ref{thm:no-edges}, both formulas
have the same linear term, \((2k-2)n-\binom{2k-1}{2}+1\).
The constant term for the matching is at most \(\binom{4k-3}{2}+2\),
which is strictly less than the constant term
\(\binom{4k-2}{2}+1\) for \(kP_4\). Hence the two anti-Ramsey
numbers are equal precisely when the common linear term is at least
\(\binom{4k-2}{2}+1\). Subtracting this constant from the linear
term gives
\begin{equation}\label{eq:crossover}
	(2k-2)n-\binom{2k-1}{2}-\binom{4k-2}{2}
	=(2k-2)(n-5k+1)+k-2.
\end{equation}
This difference is strictly increasing in \(n\). It equals
\(-k<0\) at \(n=5k-2\) and \(k-2\ge0\) at \(n=5k-1\).
Consequently, deleting any nonempty set of middle edges from
\(kP_4\) strictly decreases its anti-Ramsey number when
\(4k\le n\le5k-2\) and preserves it when \(n\ge5k-1\).

For \(k=1\), deleting the middle edge of \(P_4\) leaves \(2P_2\).
The values stated above give \(\AR(4,P_4)=\AR(4,2P_2)=3\), whereas
\(\AR(n,P_4)=2>1=\AR(n,2P_2)\) for every \(n\ge5\).

\section{Auxiliary results}

Write \(e(G)=|E(G)|\) and let \(e_G(S,T)\) count the edges between
disjoint vertex sets \(S\) and \(T\). For \(S\subseteq V(G)\), write
\(G[S]\) for the subgraph induced by \(S\) and \(G-S\) for the graph
obtained by deleting \(S\). A
\emph{representative graph} of an edge-coloring of \(K_n\) is a
spanning subgraph containing exactly one edge of each color. Any
rainbow subgraph extends to a representative graph by choosing one
edge of each remaining color.

The Tur\'an number \(\ex(n,F)\) is the maximum number of
edges in an \(n\)-vertex graph containing no copy of \(F\).

{For all integers \(k\ge1\) and \(n\ge4k\), we use the bound}
\begin{equation}\label{eq:paths}
	\ex(n,kP_4)\le
	\max\left\{\binom{4k-1}{2}+n-4k+1,\ (2k-1)(n-k)\right\}.
\end{equation}
{For \(k\ge2\), this follows from Yuan and Zhang's exact formula
\cite[Corollary~3.1]{yuan-zhang} by bounding \(\ex(n-4k+1,P_4)\) by
\(n-4k+1\). Indeed, every connected \(P_4\)-free graph is a star,
a triangle, or an isolated vertex, so \(\ex(s,P_4)\le s\).
The same observation gives \eqref{eq:paths} for \(k=1\).}

The following lemma extends the edge-counting bounds of Ghalavand
et al.~\cite{edge-deletion} to include the case in which the matching
consists of two edges.

\begin{lemma}\label{lem:incidence}
	Let $r\ge1$ and $q\ge2$ be integers, and let $G$ be a graph containing a copy $F$ of $rP_4\cup qP_2$ but
	no copy of $(r+1)P_4\cup(q-2)P_2$.
	Let $P^{(1)},\ldots,P^{(r)}$ and $e_1,\ldots,e_q$ be the
	$P_4$ components and isolated edges of $F$, respectively. Set
	\[
	W=\bigcup_{j=1}^{r}V(P^{(j)}),\qquad
	Z_i=V(e_i),\qquad
	Z=\bigcup_{i=1}^{q}Z_i,
	\]
	and let $U=V(G)\setminus(W\cup Z)$. Then
	$G[Z]\cong qP_2$ and
	\[
	e_G(U,Z)\le\min\{2|U|,|U|+q\}.
	\]
	Furthermore, let $P=w_1w_2w_3w_4$ be any $P_4$ component
	of $F$. If both $\{w_1,w_2\}$ and $\{w_3,w_4\}$ have
	neighbors in $Z$, then all neighbors of $V(P)$ in $Z$
	belong to a single pair $Z_i$, and hence
	$e_G(V(P),Z)\le8$.
	Otherwise, $e_G(V(P),Z)\le2q+2$.
	In particular,
	\[
	e_G(W,Z)\le r\max\{8,2q+2\}.
	\]
\end{lemma}

\begin{proof}
	By hypothesis, $G$ contains no copy of
	$(r+1)P_4\cup(q-2)P_2$.
	
	\medskip
	\noindent\textbf{(i)} $G[Z]\cong qP_2$.
	
	Suppose that there is an edge between two distinct pairs
	$Z_i=\{x_i,y_i\}$ and $Z_j=\{x_j,y_j\}$, say $x_ix_j$.
	Then $y_ix_ix_jy_j$ is a copy of $P_4$.
	Together with the $r$ paths and the remaining $q-2$ isolated
	edges of $F$, it forms a copy of
	$(r+1)P_4\cup(q-2)P_2$, a contradiction.
	Hence there are no edges between distinct pairs, and therefore
	$G[Z]\cong qP_2$.
	
	\medskip
	\noindent\textbf{(ii)}
	$e_G(U,Z)\le\min\{2|U|,|U|+q\}$.
	
	First, we show that each vertex of $U$ has neighbors in at most
	one pair $Z_i$.
	Suppose that some vertex $x\in U$ has neighbors $x_i\in Z_i$
	and $x_j\in Z_j$, where $i\ne j$.
	Let $y_i$ be the other vertex of $Z_i$.
	Then $y_ix_ixx_j$ is a copy of $P_4$ disjoint from the $r$
	paths and the $q-2$ isolated edges of $F$ other than $e_i$
	and $e_j$. This gives the forbidden forest, a contradiction.
	
	Since each pair contains exactly two vertices, every vertex
	of $U$ has at most two neighbors in $Z$. Consequently,
	\[
	e_G(U,Z)\le 2|U|.
	\]
	
	Next, suppose that a vertex $x\in U$ is adjacent to both
	vertices of some pair $Z_i=\{x_i,y_i\}$.
	If another vertex $y\in U\setminus\{x\}$ has a neighbor
	in $Z_i$, say $x_i$, then $yx_iy_ix$ is a copy of $P_4$.
	Together with the $r$ paths and any $q-2$ of the remaining
	$q-1$ isolated edges of $F$, it forms the forbidden forest.
	
	Thus, whenever a vertex of $U$ is adjacent to both vertices
	of a pair $Z_i$, no other vertex of $U$ has a neighbor in
	that pair. Since there are $q$ pairs, at most $q$ vertices
	of $U$ can have two neighbors in $Z$, while every other
	vertex of $U$ has at most one neighbor in $Z$. Hence
	\[
	e_G(U,Z)\le |U|+q.
	\]
	Combining the two bounds gives
	\[
	e_G(U,Z)\le\min\{2|U|,|U|+q\}.
	\]
	
	\medskip
	\noindent\textbf{(iii)}
	$e_G(W,Z)\le r\max\{8,2q+2\}$.
	
	Let $P=w_1w_2w_3w_4$ be an arbitrary $P_4$ component of $F$.
	We distinguish two cases.
	
	\smallskip
	\noindent\textit{Case 1. Both $\{w_1,w_2\}$ and
		$\{w_3,w_4\}$ have neighbors in $Z$.}
	
	Suppose that the neighbors of $V(P)$ in $Z$ meet at least two pairs. Then there exist distinct pairs $Z_i$
	and $Z_j$ such that
	\[
	e_G(\{w_1,w_2\},Z_i)\ge1
	\quad\text{and}\quad
	e_G(\{w_3,w_4\},Z_j)\ge1.
	\]
	Indeed, both end edges of $P$ have neighbors in $Z$,
	and their combined neighborhoods meet at least two pairs.
	
	The edge $w_1w_2$, the matching edge $e_i$, and an edge
	joining them form a copy of $P_4$. Similarly, the edge
	$w_3w_4$, the matching edge $e_j$, and an edge joining
	them form another copy of $P_4$.
	
	These two paths are vertex-disjoint. Together with the
	remaining $r-1$ paths and $q-2$ isolated edges of $F$,
	they form a copy of $(r+1)P_4\cup(q-2)P_2$, a contradiction.
	
	Therefore, all neighbors of $V(P)$ in $Z$ belong to a
	single pair $Z_i$. Since $|V(P)|=4$ and $|Z_i|=2$, we obtain
	\[
	e_G(V(P),Z)\le4\cdot2=8.
	\]
	
	\smallskip
	\noindent\textit{Case 2. At least one of $\{w_1,w_2\}$ and
		$\{w_3,w_4\}$ has no neighbor in $Z$.}
	
	By reversing the order of $P$ if necessary, we may assume
	that neither $w_3$ nor $w_4$ has a neighbor in $Z$.
	For $i=1,2$, let
	\[
	N_i=N_G(w_i)\cap Z.
	\]
	Then
	\[
	e_G(V(P),Z)=|N_1|+|N_2|.
	\]
	
	If $N_1$ meets at most one pair, then $|N_1|\le2$.
	Since $|N_2|\le|Z|=2q$, it follows that
	\[
	e_G(V(P),Z)\le2q+2.
	\]
	
	Now suppose that $N_1$ meets at least two distinct pairs.
	For any $z\in N_1$, choose a vertex $y\in N_1$ belonging
	to a different pair. Let $z'$ and $y'$ be the other
	vertices of the pairs containing $z$ and $y$, respectively.
	
	If $z'\in N_2$, then
	\[
	z'w_2w_3w_4
	\quad\text{and}\quad
	zw_1yy'
	\]
	are two vertex-disjoint copies of $P_4$.
	Together with the remaining $r-1$ paths and $q-2$ isolated
	edges of $F$, they form a copy of
	$(r+1)P_4\cup(q-2)P_2$, a contradiction.
	
	It follows that for every vertex $z\in N_1$, its mate
	$z'$ does not belong to $N_2$. Since distinct vertices
	of $N_1$ have distinct mates, at least $|N_1|$ vertices
	of $Z$ are excluded from $N_2$. Consequently,
	\[
	|N_2|\le2q-|N_1|,
	\]
	and hence
	\[
	e_G(V(P),Z)=|N_1|+|N_2|\le2q.
	\]
	
	Thus, in both cases,
	\[
	e_G(V(P),Z)\le\max\{8,2q+2\}.
	\]
	Summing this inequality over the $r$ paths of $F$ gives
	\[
	e_G(W,Z)\le r\max\{8,2q+2\},
	\]
	which completes the proof.
\end{proof}

\begin{lemma}\label{lem:colors}
Let \(Z\) be the six endpoints of a rainbow matching of size three in
an edge-colored complete graph. Suppose the edges on \(Z\) use only
the three matching colors. If \(f\) is an edge of a fourth color
with exactly one endpoint in \(Z\), then the edges on \(Z\), together
with \(f\), contain a rainbow \(P_4\cup P_2\) using \(f\).
\end{lemma}

\begin{proof}
	Label the matching edges \(uu'\), \(vv'\), and \(ww'\) so that
	their colors are \(1\), \(2\), and \(3\), respectively. Write
	\(f=xu\), where \(x\notin Z\).
	
	If the edges on \(Z\setminus\{u\}\) use all three matching
	colors, then they contain a rainbow \(P_4\) by
	\cite[Proposition~3.2]{small}. This path is disjoint from \(f\),
	so together they form a rainbow \(P_4\cup P_2\).
	
	Otherwise, the edges on \(Z\setminus\{u\}\) use only colors
	\(2\) and \(3\). By interchanging \(vv'\) and \(ww'\) and
	their color labels if necessary, we may assume that \(vw\)
	has color \(2\). The path \(xuu'v'\) is rainbow because its
	three edges have the color of \(f\), color \(1\), and the
	color of \(u'v'\), which is either \(2\) or \(3\).
	Both \(vw\) and \(ww'\) are disjoint from this path.
	If \(u'v'\) has color \(2\), add \(ww'\). If \(u'v'\) has
	color \(3\), add \(vw\). In either case, we obtain a rainbow
	\(P_4\cup P_2\) containing \(f\).
\end{proof}

\section{Proof of Theorem~\ref{thm:main}}

By \eqref{eq:monotonicity}, it suffices to show that
\[
\AR(n,kP_4\cup tP_2)\le \AR(n,(2k+t)P_2).
\]
We first prove the bound for \(t\ge2\) and then use this result
to handle the case \(t=1\).

\medskip
\noindent\textbf{Case 1. \(t\ge2\).}
We induct on \(k\). For each \(k\), the induction statement covers
all \(t\ge2\) and all \(n\ge4k+2t\). The case \(k=1\) follows
from Ghalavand et al.\ \cite[Theorem~1.3]{edge-deletion}.

Let \(k\ge2\), assume the result holds for \(k-1\), and fix
\(t\ge2\) and \(n\ge4k+2t\). Suppose that an edge-coloring of \(K_n\)
uses more than \(\AR(n,(2k+t)P_2)\) colors and contains no rainbow
\(kP_4\cup tP_2\). {Since \(4(k-1)+2(t+2)=4k+2t\le n\), the induction hypothesis with
\(k-1\) paths and \(t+2\) isolated edges gives}
\[
  \AR(n,(k-1)P_4\cup(t+2)P_2)=\AR(n,(2k+t)P_2).
\]
Thus the coloring contains a rainbow subgraph \(F\) that is isomorphic to
\((k-1)P_4\cup(t+2)P_2\). Extend \(F\) to a representative graph
\(G\) by choosing one edge of each remaining color. Every subgraph of
\(G\) is rainbow, and \(e(G)\geq\AR(n,(2k+t)P_2)+1\).

Let \(W\) be the set of vertices in the \(k-1\) copies of \(P_4\)
in \(F\), and for each \(i\) with \(1\le i\le t+2\), let \(Z_i\)
be the \(2\)-set of endpoints of the \(i\)th copy of \(P_2\) in \(F\).
Put
\[
Z=\bigcup_{i=1}^{t+2}Z_i
\qquad\text{and}\qquad
U=V(G)\setminus V(F).
\]
Since \(F\) has \(4k+2t\) vertices, we have \(|U|=n-4k-2t\).
For each \(i\), let \(c_i\) be the number of edges of \(G\) with
at least one endpoint in \(Z_i\). Relabel the \(2\)-sets so that
\(c_1\le\cdots\le c_{t+2}\), and let
\[
H=G-(Z_1\cup\cdots\cup Z_t).
\]

We now apply Lemma~\ref{lem:incidence} with \(r=k-1\) and \(q=t+2\).
The lemma shows that no edge joins two distinct \(2\)-sets \(Z_i\)
and \(Z_j\). Thus, deleting \(\bigcup_{i=1}^{t}Z_i\) from \(G\)
removes exactly \(c_1+\cdots+c_t\) edges. Moreover, the sum of all
\(t+2\) counts includes each of the \(t+2\) matching edges once
and each edge from \(Z\) to \(U\) or \(W\) once. Hence,
\[
\sum_{i=1}^{t+2}c_i=t+2+e_G(U,Z)+e_G(W,Z).
\]
Since \(c_1\le\cdots\le c_{t+2}\), we obtain
\begin{align*}
	\frac{e(G)-e(H)}{t}
	&=\frac{1}{t}\sum_{i=1}^{t}c_i
	\le \frac{1}{t+2}\sum_{i=1}^{t+2}c_i\\
	&=1+\frac{e_G(U,Z)+e_G(W,Z)}{t+2}.
\end{align*}

Using Lemma~\ref{lem:incidence} again, we obtain
\[
\frac{e(G)-e(H)}{t}
\le 1+\frac{2|U|}{t+2}+\frac{(2t+6)(k-1)}{t+2}.
\]
Since \(t+2\ge4\), \(2t+6\le3(t+2)\), and \(|U|=n-4k-2t\), we have
\[
\frac{e(G)-e(H)}{t}
\le 1+\frac{|U|}{2}+3(k-1)
=\frac n2+k-t-2.
\]

If \(H\) contained \(k\) vertex-disjoint copies of \(P_4\), then
these paths, together with the \(t\) deleted matching edges, would
form a copy of \(kP_4\cup tP_2\) in \(G\), a contradiction.
Thus \(H\) is \(kP_4\)-free. Since \(H\) has \(n-2t\) vertices,
we have \(e(H)\le\ex(n-2t,kP_4)\). Combining this with the bound
on \(e(G)-e(H)\) and applying \eqref{eq:paths}, we obtain
\[
\begin{aligned}
	e(G)
	&\le \ex(n-2t,kP_4)+t\left(\frac n2+k-t-2\right)\\
	&\le \max\left\{\binom{4k-1}{2}+n-4k-2t+1,\
	(2k-1)(n-2t-k)\right\}\\
    &\qquad {}+t\left(\frac n2+k-t-2\right).
\end{aligned}
\]

To determine which term gives the maximum, we subtract the second
term from the first and obtain
\[
\binom{4k-1}{2}+n-4k-2t+1-(2k-1)(n-2t-k)
=(2k-2)(5k+2t-n)-(k-2).
\]
If \(n\le5k+2t-1\), this difference is at least
\((2k-2)-(k-2)=k>0\). If \(n\ge5k+2t\), it is at most
\(-(k-2)\le0\). Hence,
\begingroup\small
\begin{equation}\label{eq:induction-upper}
	e(G)\le
	\begin{cases}
		\displaystyle \binom{4k-1}{2}+n-4k-2t+1
		+t\left(\frac n2+k-t-2\right),
		& n\le5k+2t-1,\\[8pt]
		\displaystyle (2k-1)(n-2t-k)
		+t\left(\frac n2+k-t-2\right),
		& n\ge5k+2t.
	\end{cases}
\end{equation}
\endgroup

On the other hand, \(G\) has one edge of each color, and the coloring
uses more than \(\AR(n,(2k+t)P_2)\) colors. Hence
\(e(G)\ge\AR(n,(2k+t)P_2)+1\). Substituting \(m=2k+t\) in
\eqref{eq:matching}, we obtain
\begin{equation}\label{eq:induction-lower}
	e(G)\ge
	\begin{cases}
		40,
		& n=4k+2t,\quad k=t=2,\\[4pt]
		\displaystyle \binom{4k+2t-3}{2}+3,
		& n=4k+2t,\quad 2k+t\ge7,\\[10pt]
		\displaystyle \binom{4k+2t-3}{2}+2,
		& \substack{n>4k+2t,\\ 2n\le10k+5t-7,}\\[6pt]
		\displaystyle (2k+t-2)n-\binom{2k+t-1}{2}+2,
		& \substack{n>4k+2t,\\ 2n>10k+5t-7.}
	\end{cases}
\end{equation}

To complete the proof for \(t\ge2\), it suffices to show that
\eqref{eq:induction-upper} and \eqref{eq:induction-lower}
contradict each other. We consider the following two subcases.

\smallskip
\noindent\textbf{Subcase 1.} \(4k+2t\le n\le5k+2t-1\).

First suppose that \(n=4k+2t\). Then the matching is spanning.
Since \(k,t\ge2\), we have \(2k+t\ge6\). If \(2k+t=6\), then
\(k=t=2\) and \(n=12\). By \eqref{eq:induction-lower} and
\eqref{eq:induction-upper}, we obtain
\[
40\le e(G)\le30,
\]
a contradiction.

For the remaining cases, we first derive a bound valid throughout
Subcase~1. The first upper bound in \eqref{eq:induction-upper}
is increasing in \(n\), since the coefficient of \(n\) is
\(1+t/2>0\). Evaluating this bound at \(n=5k+2t-1\), we obtain
\[
e(G)\le\binom{4k-1}{2}+k+\frac{t(7k-5)}{2}.
\]
Since
\[
\binom{4k+2t-3}{2}+2
-\left[\binom{4k-1}{2}+k+\frac{t(7k-5)}{2}\right]
=6+\frac{t-2}{2}(9k+4t-1)>0,
\]
it follows that
\[
e(G)<\binom{4k+2t-3}{2}+2.
\]

If \(n=4k+2t\) and \(2k+t\ge7\), then the second line of
\eqref{eq:induction-lower} gives
\[
\binom{4k+2t-3}{2}+3
\le e(G)<\binom{4k+2t-3}{2}+2,
\]
a contradiction. This completes the spanning case.

Now suppose that \(4k+2t<n\le5k+2t-1\). The matching is
nonspanning, so one of the last two lines of
\eqref{eq:induction-lower} applies.

\smallskip
\noindent\emph{(i) \(2n\le10k+5t-7\).}
By the third line of \eqref{eq:induction-lower},
\[
\binom{4k+2t-3}{2}+2
\le e(G)<\binom{4k+2t-3}{2}+2,
\]
a contradiction. 

\smallskip
\noindent\emph{(ii) \(2n>10k+5t-7\).}
The fourth line of
\eqref{eq:induction-lower} applies. Its lower bound exceeds
\(\binom{4k+2t-3}{2}+2\), since
\[
\begin{aligned}
	&(2k+t-2)n-\binom{2k+t-1}{2}+2
	-\left[\binom{4k+2t-3}{2}+2\right]\\
	&\qquad=\frac{2k+t-2}{2}\bigl(2n-10k-5t+7\bigr)>0.
\end{aligned}
\]
Thus \(e(G)>\binom{4k+2t-3}{2}+2\), contradicting the upper
bound obtained above.

\smallskip
\noindent\textbf{Subcase 2.} \(n\ge5k+2t\).

Since \(n>4k+2t\), one of the last two lines of
\eqref{eq:induction-lower} applies. We claim that in either case,
\[
e(G)\ge (2k+t-2)n-\binom{2k+t-1}{2}+2.
\]
If \(2n>10k+5t-7\), this follows directly from the fourth line.
If \(2n\le10k+5t-7\), the third line gives the same inequality,
since
\[
\begin{aligned}
	&\binom{4k+2t-3}{2}+2
	-\left[(2k+t-2)n-\binom{2k+t-1}{2}+2\right]\\
	&\qquad=\frac{2k+t-2}{2}\bigl(10k+5t-7-2n\bigr)\ge0.
\end{aligned}
\]

Subtracting the second upper bound in \eqref{eq:induction-upper}
from this lower bound gives
\[
\begin{aligned}
	&(2k+t-2)n-\binom{2k+t-1}{2}+2\\
	&\quad-\left[(2k-1)(n-2t-k)
	+t\left(\frac n2+k-t-2\right)\right]\\
	&=4k+6+\frac{t-2}{2}(n+2k+t+5)>0,
\end{aligned}
\]
since \(t\ge2\). Thus the lower bound exceeds the upper bound,
a contradiction. This completes the induction for \(t\ge2\).

\medskip
\noindent\textbf{Case 2.} \(t=1\).

For \(k=1\), Bialostocki, Gilboa, and Roditty
\cite[Proposition~6.3]{small} and \eqref{eq:matching} give
\[
\AR(n,P_4\cup P_2)=n=\AR(n,3P_2)
\]
for every \(n\ge6\).

Assume that \(k\ge2\) and \(n\ge4k+2\). Suppose that an edge-coloring
of \(K_n\) uses more than \(\AR(n,(2k+1)P_2)\) colors and contains
no rainbow \(kP_4\cup P_2\). Applying Case~1 with \(k-1\) copies
of \(P_4\) and three copies of \(P_2\), we obtain
\[
\AR(n,(k-1)P_4\cup3P_2)=\AR(n,(2k+1)P_2).
\]
Hence \(K_n\) contains a rainbow copy \(F\) of
\((k-1)P_4\cup3P_2\). Choose a representative graph \(G\) containing
\(F\). Since \(G\) has one edge of each color,
\[
e(G)\ge\AR(n,(2k+1)P_2)+1.
\]

Let \(W\) be the set of vertices in the \(k-1\) copies of \(P_4\)
in \(F\), let \(Z\) be the set of endpoints of its three matching
edges, and put \(U=V(G)\setminus V(F)\) and \(H=G-Z\). Thus
\(|U|=n-4k-2\) and \(|V(H)|=n-6\). Applying
Lemma~\ref{lem:incidence} with \(r=k-1\) and \(q=3\), we obtain
\begin{equation}\label{eq:three}
	e(G[Z])=3,\qquad
	e_G(W,Z)\le8(k-1),\qquad
	e_G(U,Z)\le2(n-4k-2).
\end{equation}

We first prove an inequality that we will use in each of the three
subcases that follow:
\begin{equation}\label{eq:three-comparison}
	\ex(n-6,(k-1)P_4)+2n+4k-14
	<\AR(n,(2k+1)P_2).
\end{equation}

Suppose first that \(k=2\). Then \(n\ge10\), and \eqref{eq:paths}
gives \(\ex(n-6,P_4)\le n-6\). By \eqref{eq:matching},
\(\AR(n,5P_2)=3n-5\) for every \(n\ge10\). Hence
\[
\ex(n-6,P_4)+2n-6
\le 3n-12<3n-5=\AR(n,5P_2).
\]
This proves \eqref{eq:three-comparison} for \(k=2\).

Now suppose that \(k\ge3\). Applying \eqref{eq:paths} with \(n-6\) vertices and \(k-1\) copies
of \(P_4\), and comparing its two terms, we obtain
\[
\ex(n-6,(k-1)P_4)\le
\begin{cases}
	\displaystyle \binom{4k-5}{2}+n-4k-1,
	& 4k+2\le n\le5k,\\[6pt]
	\displaystyle (2k-3)(n-k-5),
	& n\ge5k+1.
\end{cases}
\]

Since \(2k+1\ge7\), substituting \(m=2k+1\) in \eqref{eq:matching}
gives
\[
\AR(n,(2k+1)P_2)=
\begin{cases}
	\displaystyle \binom{4k-1}{2}+2,
	& n=4k+2,\\[10pt]
	\displaystyle \binom{4k-1}{2}+1,
	& 4k+2<n\le5k-1,\\[6pt]
	\displaystyle (2k-1)n-\binom{2k}{2}+1,
	& n\ge5k.
\end{cases}
\]
We compare the two bounds in each range.

\smallskip
\noindent\emph{(i) \(n=4k+2\).}
Adding \(2n+4k-14\) to the first upper bound for the extremal
number gives \(\binom{4k-5}{2}+3n-15\). Subtracting this from
the spanning matching formula gives
\[
\binom{4k-1}{2}+2
-\left[\binom{4k-5}{2}+3n-15\right]
=16k+3-3n=4k-3>0.
\]

\smallskip
\noindent\emph{(ii) \(4k+2<n\le5k-1\).}
The same upper bound applies, and the matching formula gives
\[
\binom{4k-1}{2}+1
-\left[\binom{4k-5}{2}+3n-15\right]
=16k+2-3n\ge k+5>0.
\]

\smallskip
\noindent\emph{(iii) \(n=5k\).}
The first upper bound for the extremal number still applies,
while the matching formula is now linear. Substituting \(n=5k\)
gives
\[
(2k-1)n-\binom{2k}{2}+1
-\left[\binom{4k-5}{2}+3n-15\right]
=3k+1>0.
\]

\smallskip
\noindent\emph{(iv) \(n\ge5k+1\).}
We use the second upper bound for the extremal number and the
linear matching formula. Their comparison gives
\[
(2k-1)n-\binom{2k}{2}+1
-\left[(2k-3)(n-k-5)+2n+4k-14\right]
=4k>0.
\]
This proves \eqref{eq:three-comparison} for every \(k\ge2\) and
\(n\ge4k+2\).

We now consider three subcases according to the number of colors
in \(K_n[Z]\) and whether an edge of \(G\) joins \(H\) to \(Z\).

\smallskip
\noindent\textbf{Subcase 2.1.} At least four colors occur in \(K_n[Z]\).

Choose an edge of \(K_n[Z]\) whose color \(\gamma\) differs from the
three matching colors. Its endpoints belong to two distinct matching
edges. These two edges and the chosen edge form a rainbow \(P_4\).
Together with the third matching edge, they form a rainbow
\(P_4\cup P_2\) on \(Z\).

{Let \(H'\) be obtained from \(H\) by deleting the representative of
\(\gamma\), if present. The other three colors of the forest on \(Z\)
are represented in \(G[Z]\), so none of its four colors occurs in \(H'\).
If} \(H'\) contained
\(k-1\) vertex-disjoint copies of \(P_4\), then these paths together
with the forest on \(Z\) would form a rainbow \(kP_4\cup P_2\),
a contradiction. Thus \(H'\) is \((k-1)P_4\)-free. Since \(H'\)
has \(n-6\) vertices and at most one edge was deleted from \(H\),
\[
e(H)\le e(H')+1\le\ex(n-6,(k-1)P_4)+1.
\]

Adding the edges incident with \(Z\) and using \eqref{eq:three},
we obtain
\[
\begin{aligned}
	e(G)
	&\le\ex(n-6,(k-1)P_4)+1+3+8(k-1)+2(n-4k-2)\\
	&=\ex(n-6,(k-1)P_4)+2n-8.
\end{aligned}
\]
Since \(k\ge2\), we have \(2n-8\le2n+4k-14\). Therefore
\eqref{eq:three-comparison} gives
\(e(G)<\AR(n,(2k+1)P_2)\), a contradiction.

\smallskip
\noindent\textbf{Subcase 2.2.} Exactly three colors occur in \(K_n[Z]\),
and an edge of \(G\) joins \(H\) to \(Z\).

Let \(yz\) be any such edge, with \(y\in V(H)\) and \(z\in Z\).
Since the three matching colors are represented in \(G[Z]\), the
edge \(yz\) has a fourth color. By Lemma~\ref{lem:colors},
\(K_n[Z\cup\{y\}]\) contains a rainbow \(P_4\cup P_2\) using \(yz\)
and the three matching colors. All four colors are represented
outside \(H\). If \(H-\{y\}\) contained \(k-1\) vertex-disjoint
copies of \(P_4\), these paths would be disjoint from this forest
and would use none of its colors. Together they would form a
rainbow \(kP_4\cup P_2\), a contradiction. Thus \(H-\{y\}\) is
\((k-1)P_4\)-free.

In particular, \(y\notin U\), since otherwise the \(k-1\) original
paths on \(W\) would all lie in \(H-\{y\}\). As \(yz\) was arbitrary,
it follows that \(e_G(U,Z)=0\).

Since \(H-\{y\}\) has \(n-7\) vertices and \(d_H(y)\le n-7\), we have
\[
e(H)=e(H-\{y\})+d_H(y)
\le \ex(n-7,(k-1)P_4)+n-7.
\]
Using \(e_G(U,Z)=0\) and \eqref{eq:three}, we obtain
\[
\begin{aligned}
	e(G)
	&=e(H)+e(G[Z])+e_G(W,Z)\\
	&\le \ex(n-7,(k-1)P_4)+(n-7)+3+8(k-1)\\
	&=\ex(n-7,(k-1)P_4)+n+8k-12.
\end{aligned}
\]
Adding an isolated vertex to a \((k-1)P_4\)-free graph preserves
this property. Hence
\(\ex(n-7,(k-1)P_4)\le\ex(n-6,(k-1)P_4)\). Moreover,
\(n+8k-12\le2n+4k-14\), since \(n\ge4k+2\). Therefore, by
\eqref{eq:three-comparison},
\[
e(G)\le\ex(n-6,(k-1)P_4)+2n+4k-14
<\AR(n,(2k+1)P_2),
\]
contrary to the choice of \(G\).

\smallskip
\noindent\textbf{Subcase 2.3.} Exactly three colors occur in \(K_n[Z]\),
and no edge of \(G\) joins \(H\) to \(Z\).

Since \(e(G[Z])=3\), we have \(e(G)=e(H)+3\).
By \cite[Proposition~3.2]{small}, \(K_n[Z]\) contains a rainbow
\(P_4\). Its three colors are the matching colors, so none of them
occurs in \(H\).

Choose an edge \(uv\) on one of the original \(k-1\) paths in \(H\).
If \(H-\{u,v\}\) contained \(k-1\) vertex-disjoint copies of \(P_4\),
then these paths together with \(uv\) would form a rainbow
\((k-1)P_4\cup P_2\) in \(H\). Adding the rainbow \(P_4\) on \(Z\)
would give a rainbow \(kP_4\cup P_2\), a contradiction.
Thus \(H-\{u,v\}\) is \((k-1)P_4\)-free and has \(n-8\) vertices.

Deleting \(u\) and \(v\) from \(H\) removes
\(d_H(u)+d_H(v)-1\) edges, since \(uv\) is counted in both degrees.
As each degree is at most \(n-7\), we obtain
\[
\begin{aligned}
	e(H)
	&=e(H-\{u,v\})+d_H(u)+d_H(v)-1\\
	&\le\ex(n-8,(k-1)P_4)+2n-15.
\end{aligned}
\]
Consequently,
\[
e(G)=e(H)+3\le\ex(n-8,(k-1)P_4)+2n-12.
\]
Since \(\ex(n-8,(k-1)P_4)\le\ex(n-6,(k-1)P_4)\) and
\(2n-12\le2n+4k-14\), \eqref{eq:three-comparison} gives
\[
e(G)\le\ex(n-6,(k-1)P_4)+2n+4k-14
<\AR(n,(2k+1)P_2),
\]
again a contradiction. This completes the proof of
Theorem~\ref{thm:main}.

\section{Proof of Theorem~\ref{thm:no-edges}}
\label{sec:no-edges}

We first prove the lower bound by giving a coloring of \(K_n\)
for each of the two ranges of \(n\).

Suppose first that \(4k\le n\le5k-2\). Choose a set \(S\) of
\(4k-2\) vertices, give each edge with both endpoints in \(S\) a
distinct color, and give all remaining edges one new color. This
coloring uses \(\binom{4k-2}{2}+1\) colors.

Every copy of \(kP_4\) has \(4k\) vertices, so at least two of
its vertices lie outside \(S\). If only one edge of the copy had
the new color, then every vertex outside \(S\) in the copy would
have to be an endpoint of that edge. Both endpoints would therefore
lie outside \(S\), and neither could be incident with another edge
of the copy. Thus the edge would form a \(P_2\) component, which
is impossible. It follows that every copy of \(kP_4\) contains at
least two edges of the new color. Hence
\[
\AR(n,kP_4)\ge\binom{4k-2}{2}+1
\qquad\text{for }4k\le n\le5k-2.
\]

Now suppose that \(n\ge5k-1\). Choose a set \(S\) of \(2k-2\)
vertices, give each edge with at least one endpoint in \(S\) a
distinct color, and give all remaining edges one new color. The
number of colors is
\[
\binom{2k-2}{2}+(2k-2)(n-2k+2)+1
=(2k-2)n-\binom{2k-1}{2}+1.
\]
In any copy of \(kP_4\), the two end edges of each path together
form a matching of size \(2k\). Since the matching edges are
vertex-disjoint, at most \(|S|=2k-2\) of them meet \(S\).
Thus at least two matching edges have the new color, so the copy
is not rainbow. Hence
\[
\AR(n,kP_4)\ge(2k-2)n-\binom{2k-1}{2}+1
\qquad\text{for }n\ge5k-1.
\]
This completes the proof of the lower bound.

{We first give a proof of the upper bound for \(k=2\).} It suffices to show that
\[
\AR(8,2P_4)\le16
\qquad\text{and}\qquad
\AR(n,2P_4)\le2n-2\quad\text{for }n\ge9.
\]

\smallskip
\noindent\textbf{Case 1.} \(n=8\).

Suppose that an edge-coloring of \(K_8\) uses at least \(17\) colors
and contains no rainbow \(2P_4\). By Theorem~\ref{thm:main} and
\eqref{eq:matching},
\[
\AR(8,P_4\cup2P_2)=\AR(8,4P_2)=14.
\]
Hence there is a rainbow copy of \(P_4\cup2P_2\). Choose a
representative graph \(G\) containing this forest. Let \(W\) be
the vertex set of its \(P_4\), and let \(Z\) be the set of endpoints
of its two matching edges. By Lemma~\ref{lem:incidence},
\(e(G[Z])=2\) and \(e_G(W,Z)\le8\). Since \(|W|=4\), we obtain
\[
17\le e(G)=e(G[W])+e_G(W,Z)+e(G[Z])
\le\binom42+8+2=16,
\]
a contradiction.

\smallskip
\noindent\textbf{Case 2.} \(n\ge9\).

Suppose that an edge-coloring of \(K_n\) uses at least \(2n-1\)
colors and contains no rainbow \(2P_4\). By
\cite[Theorem~3.1]{jin-li-cycles}, there are two vertex-disjoint
cycles whose union is rainbow. At least one of them is a triangle,
since otherwise each cycle contains a \(P_4\).

{Write \(C_\ell\) for a cycle of length \(\ell\) and \(\chi(e)\) for the color of an edge \(e\).
The following claim restricts the possible cycle lengths.}

\begin{claim}\label{claim-no-edge-1}
	Let \(T=abca\) and \(C_{\ell}=v_1v_2\cdots v_{\ell}v_1\) be
	vertex-disjoint cycles whose union is rainbow, where \(\ell\ge4\).
	Put \(S=V(T)\cup V(C_{\ell})\) and \(U=V(K_n)\setminus S\).
	Then \(|U|\le1\).
\end{claim}

\begin{proof}
	{For any} \(x\in U\),
	we first show that \(\chi(xa)=\chi(bc)\). If these colors were
	different, then at least one of \(xabc\) and \(xacb\) would be a
	rainbow \(P_4\), since \(\chi(ab)\ne\chi(ac)\). The only color of
	this path that could occur on \(C_{\ell}\) is \(\chi(xa)\).
	Deleting the edge of that color from \(C_{\ell}\), if present,
	leaves a \(P_4\) using none of the colors of the first path. This
	gives a rainbow \(2P_4\), a contradiction. By symmetry,
	\[
	\chi(xa)=\chi(bc),\qquad
	\chi(xb)=\chi(ac),\qquad
	\chi(xc)=\chi(ab).
	\]
	Now suppose that \(x,y\in U\) are distinct. The path \(xaby\)
	{has colors \(\chi(bc)\), \(\chi(ab)\), and \(\chi(ac)\), respectively.} Thus it
	is rainbow and uses only the colors of \(T\). Together with any
	\(P_4\) on \(C_{\ell}\), it forms a rainbow \(2P_4\). This
	contradiction proves that \(|U|\le1\).
\end{proof}

By Claim~\ref{claim-no-edge-1}, there is no rainbow \(C_3\cup C_4\),
since such a union would leave \(n-7\ge2\) vertices outside it.
For the rest of the proof, we first consider the case of two
vertex-disjoint triangles whose union is rainbow. We then consider
the case in which one of the two cycles has length at least five.

\smallskip
\noindent\textbf{Subcase 2.1.} There is a rainbow \(C_3\cup C_3\).

Let \(A\) and \(B\) be two vertex-disjoint triangles whose union
is rainbow, and choose a representative graph \(G\) containing
both triangles. Put
\[
S=V(A)\cup V(B),\qquad U=V(G)\setminus S,\qquad |U|=n-6\ge3.
\]
We first bound the number of edges of \(G\) with both endpoints
in \(S\).

\begin{claim}\label{claim-no-edge-2}
	\(e(G[S])\le13\).
\end{claim}

\begin{proof}
	Suppose that \(e(G[S])\ge14\). Since \(|S|=6\), at most one edge
	is missing from \(G[S]\). 
	We show that
	\[
	\chi(xy)=\chi(ya)
	\qquad\text{for all distinct \(x,y\in U\) and every \(a\in S\).}
	\]
	
	Suppose otherwise, and delete from \(G[S]\) the representatives
	of \(\chi(xy)\) and \(\chi(ya)\), if present. Denote the resulting
	graph by \(G'\). At most three edges of the complete graph on \(S\)
	are missing from \(G'\). We may choose a neighbor \(b\) of \(a\)
	in \(G'\) so that at most two edges are missing on
	\(S\setminus\{a,b\}\), i.e., \(e(G'[S\setminus\{a,b\}])\ge4\). Indeed, if at most two edges are missing
	from \(G'\), or if a missing edge is incident with \(a\), then
	any neighbor \(b\) of \(a\) in \(G'\) will do. Otherwise, all three missing
	edges avoid \(a\), so we may take \(b\) to be an endpoint of one
	{of them. A graph on four vertices with at least four edges contains
a \(P_4\), so \(G'[S\setminus\{a,b\}]\) contains such a path.
Its edges and \(ab\) have distinct colors, all different from
\(\chi(xy)\) and \(\chi(ya)\). Together with \(xyab\), this gives a
rainbow \(2P_4\), a contradiction.}
	{For each fixed \(y\in U\), the displayed identity gives the same color
on all edges from \(y\) to \(S\) and to \(U\setminus\{y\}\).
The edge \(xy\) shows that this color is the same for all \(y\in U\).
Thus all edges incident with \(U\) have one color,}
	and the coloring uses at most
	\[
	\binom{6}{2}+1=16
	\]
	colors. This contradicts the assumption that the coloring uses at least
	\(2n-1\ge17\) colors. Hence \(e(G[S])\le13\), as claimed.
\end{proof}

{Let \(U'\subseteq U\) with \(|U'|\ge2\).} 
Each vertex of \(U'\) has at most one neighbor in each triangle.
Indeed, two neighbors in \(A\), together with the third vertex of
\(A\), would give a \(C_4\) disjoint from \(B\). Also, if distinct
vertices \(x,y\in U'\) had neighbors in \(A\) and \(B\), respectively,
then \(x\) together with \(A\), and \(y\) together with \(B\),
would give a \(2P_4\) in \(G\). Hence either every vertex of \(U'\)
has at most one neighbor in \(S\), or one vertex has two neighbors
in \(S\) and all others have none. {Since \(|U'|\ge2\), both possibilities give}
\begin{equation}\label{equ-no-edge-1}
e_G(U',S)\le |U'|.	
\end{equation}

We now distinguish two cases according to whether \(G[U]\)
contains a \(P_4\).

\smallskip
\noindent{(i)} \(G[U]\) contains a \(P_4\).

Fix such a path \(P\). No edge of \(G\) joins \(A\) to \(B\),
since such an edge, together with one edge from each triangle,
would form a \(P_4\) disjoint from \(P\). Thus \(e(G[S])=6\).
Moreover, no vertex of \(U\setminus V(P)\) has a neighbor in \(S\),
since it would extend one of the triangles to a \(P_4\) disjoint
from \(P\). {Applying \eqref{equ-no-edge-1} with \(U'=V(P)\) gives \(e_G(U,S)=e_G(V(P),S)\le4\).} 

The graph \(G[U]\) contains no cycle \(C\) of length at least four.
Otherwise, \(A\cup C\) would be rainbow and all three vertices of
\(B\) would lie outside it, contrary to Claim~\ref{claim-no-edge-1}.
Hence, by the Erd\H{o}s--Gallai theorem \cite{erdos-gallai},
\[
e(G[U])\le\left\lfloor\frac{3(|U|-1)}{2}\right\rfloor.
\]
Using this together with  \(e(G[S])=6\) and \(e_G(U,S)\le4\), we obtain
\[
e(G)\le 6+4+\left\lfloor\frac{3(|U|-1)}{2}\right\rfloor
\le 10+2|U|=2n-2,
\]
contrary to \(e(G)\ge2n-1\).

\smallskip
\noindent{(ii)} \(G[U]\) is \(P_4\)-free.

Every component of \(G[U]\) is a star, a triangle, or an isolated
vertex, so \(e(G[U])\le |U|\). If \(e(G[S])\le10\), then
\[
e(G)\le10+|U|+|U|=2n-2,
\]
a contradiction. Thus, by Claim~\ref{claim-no-edge-2},
\[
11\le e(G[S])\le13.
\]
Since \(A\) and \(B\) have six edges in total, at least five edges
of \(G\) join \(A\) to \(B\). At most three of these edges are
incident with any one vertex. Hence, for each vertex of either
triangle, at least one of the other two vertices has a neighbor
in the opposite triangle.

We show that every vertex of \(U\) with a neighbor in \(S\) is
isolated in \(G[U]\). Suppose that \(z\in U\) has a neighbor
\(z'\in U\) and, by symmetry, a neighbor \(a\in V(A)\). Write
\(V(A)=\{a,a',a''\}\), where \(a'\) has a neighbor in \(B\).
Then \(z'zaa''\) is a \(P_4\), while \(a'\) together with \(B\)
gives a disjoint \(P_4\), a contradiction.

Moreover, since at least five edges join \(A\) to \(B\), some
vertex of \(A\) has two neighbors in \(B\). This vertex and the
three vertices of \(B\) therefore contain a \(C_4\). It follows
that \(G[U]\) contains no triangle, since such a triangle and
this \(C_4\) would form a rainbow \(C_3\cup C_4\). As \(G[U]\)
is also \(P_4\)-free, it is a forest.

We now show that \(e(G[U])+e_G(U,S)\le |U|\). If no edge joins
\(U\) to \(S\), this follows immediately because \(G[U]\) is a
forest. Otherwise, \(G[U]\) has an isolated vertex and, since
\(|U|\ge3\), at least two components. Choose one vertex from each
component and let \(U'\) be the set of chosen vertices. Every
vertex of \(U\) with a neighbor in \(S\) forms a component by
itself and hence belongs to \(U'\). Thus
\(e_G(U,S)=e_G(U',S)\). Since \(G[U]\) is a forest with
\(|U'|\) components, \eqref{equ-no-edge-1} gives
\[
e(G[U])+e_G(U,S)=e(G[U])+e_G(U',S)
{=|U|-|U'|+e_G(U',S)\le |U|.}
\]
Consequently, by Claim~\ref{claim-no-edge-2} and \(|U|\ge3\),
\[
e(G)=e(G[S])+e_G(U,S)+e(G[U])
\le13+|U|\le10+2|U|=2n-2,
\]
contrary to \(e(G)\ge2n-1\). This rules out a rainbow
\(C_3\cup C_3\).

\smallskip
\noindent\textbf{Subcase 2.2.} There is a rainbow
\(C_3\cup C_{\ell}\) with \(\ell\ge4\).

Fix the triangle \(T\), and choose a shortest cycle \(C_{\ell}\)
disjoint from \(T\) such that \(T\cup C_{\ell}\) is rainbow.
Subcase~2.1 excludes \(\ell=3\), and
Claim~\ref{claim-no-edge-1} excludes \(\ell=4\). Thus \(\ell\ge5\).

Choose a representative graph \(G\) containing \(T\cup C_{\ell}\).
By the choice of \(C_{\ell}\), no chord of \(C_{\ell}\) belongs to
\(G\), since such a chord would give a shorter cycle whose union
with \(T\) is rainbow. Also, no edge of \(G\) joins \(T\) to
\(C_{\ell}\). Indeed, if \(av\) were such an edge with \(a\in V(T)\)
and \(v\in V(C_{\ell})\), then \(v\) together with \(T\) would
give a \(P_4\), while \(C_{\ell}-v\) would contain a disjoint
\(P_4\), since \(\ell-1\ge4\).

Thus, \(G[V(T)\cup V(C_{\ell})]\) has exactly \(\ell+3\) edges. By Claim~\ref{claim-no-edge-1}, at most one vertex lies
outside this union. If there is no such vertex, then \(e(G)=n\).
If there is one such vertex, then the union spans \(n-1\) edges
and the remaining vertex has degree at most \(n-1\). In either
case, \(e(G)\le2n-2\), contrary to \(e(G)\ge2n-1\).
This completes the proof of the upper bound for \(n\ge9\).

It remains to prove the upper bound for \(k\ge3\). Fix \(n\ge4k\).
Suppose that an edge-coloring of \(K_n\) contains no rainbow
\(kP_4\) and uses more colors than {the bound in Theorem~\ref{thm:no-edges}, namely}
\begin{equation}\label{eq:pure-target}
	\begin{cases}
		\displaystyle \binom{4k-2}{2}+1, & 4k\le n\le5k-2,\\[5pt]
		\displaystyle (2k-2)n-\binom{2k-1}{2}+1, & n\ge5k-1.
	\end{cases}
\end{equation}
The linear expression minus the constant expression in
\eqref{eq:pure-target} is \((2k-2)(n-5k+1)+k-2\).
Thus \eqref{eq:pure-target} gives the larger of the two expressions
in each range. In the matching formula
\eqref{eq:matching} for \(2kP_2\), the linear expression is the
same, and the constant expression is at most
\(\binom{4k-3}{2}+2\le\binom{4k-2}{2}+1\), including when
\(n=4k\). Thus the coloring uses more than \(\AR(n,2kP_2)\)
colors. By Theorem~\ref{thm:main},
\[
\AR(n,(k-1)P_4\cup2P_2)=\AR(n,2kP_2).
\]
Hence the coloring contains a rainbow copy \(F\) of
\((k-1)P_4\cup2P_2\). We may extend any such \(F\) to a
representative graph \(G\) by choosing one edge of each remaining
color. Every subgraph of \(G\) is rainbow, and \(e(G)\) is the
number of colors in the coloring.

For each such pair \((F,G)\), let \(W\)
be the set of vertices in its \(k-1\) paths of order four, let
\(Z\) be the set of endpoints of its two matching edges, and put
\(U=V(G)\setminus V(F)\) and \(H=G-Z\). Thus
\[
|W|=4k-4,\qquad |Z|=4,\qquad |U|=n-4k.
\]
Applying Lemma~\ref{lem:incidence} with \(r=k-1\) and \(q=2\),
we obtain
\begin{equation}\label{eq:pure-incidence}
	e(G[Z])=2,\qquad e_G(W,Z)\le8(k-1),\qquad
	e_G(U,Z)\le n-4k+2.
\end{equation}

We distinguish two cases according to the colors on the four matching
endpoints as \(F\) ranges over all rainbow copies in \(K_n\).

\smallskip
\noindent\textbf{Case 1.} For some choice of \(F\), at least three
colors occur in \(K_n[Z]\).

Fix such a forest \(F\) and a representative graph \(G\) containing it.
An edge on \(Z\) whose color differs
from the two matching colors joins the two matching edges to form
a rainbow \(P_4\). Let \(\gamma\) be the color of this edge, and
let \(H'\) be obtained from \(H\) by deleting the representative
of \(\gamma\) if it belongs to \(H\). The two matching colors
are represented in \(G[Z]\), so none of the three colors of the
path on \(Z\) occurs in \(H'\). If \(H'\) contained \(k-1\)
vertex-disjoint copies of \(P_4\), these paths together with the
path on \(Z\) would form a rainbow \(kP_4\). Hence \(H'\) is
\((k-1)P_4\)-free. Since \(H'\) has \(n-4\) vertices,
\[
e(H)\le e(H')+1\le\ex(n-4,(k-1)P_4)+1.
\]
Adding the edges incident with \(Z\) and using
\eqref{eq:pure-incidence}, we obtain
\[
e(G)\le\ex(n-4,(k-1)P_4)+n+4k-3.
\]
By \eqref{eq:paths}, we obtain
\[
e(G)\le
\begin{cases}
	\displaystyle \binom{4k-5}{2}+2n-2,
	& n\le5k-2,\\[5pt]
	\displaystyle (2k-3)(n-k-3)+n+4k-3,
	& n\ge5k-1.
\end{cases}
\]

If \(n\le5k-2\), subtracting the first upper bound from the
constant term in \eqref{eq:pure-target} gives
\[
\binom{4k-2}{2}+1-
\left[\binom{4k-5}{2}+2n-2\right]
=12k-9-2n\ge2k-5>0.
\]
If \(n\ge5k-1\), subtracting the second upper bound from the
linear term in \eqref{eq:pure-target} gives
\[
(2k-2)n-\binom{2k-1}{2}+1
-\bigl[(2k-3)(n-k-3)+n+4k-3\bigr]
=2(k-3)\ge0.
\]
In either range, \(e(G)\) is at most the bound in
\eqref{eq:pure-target}, contrary to the choice of \(G\).

\smallskip
\noindent\textbf{Case 2.} For every rainbow copy \(F\) in \(K_n\),
exactly two colors occur in \(K_n[Z]\).

Among all pairs \((F,G)\), choose one for which \(e_G(W,Z)\) is
as large as possible. Write the two matching edges as \(uu'\) and
\(vv'\). We first show that every vertex of \(Z\) is an
endpoint of a two-edge path on \(Z\) using both matching colors.
By symmetry, it suffices to consider \(u\). If all three paths
\(uu'v\), \(uvu'\), and \(uvv'\) were monochromatic, then the
edges \(uu'\), \(u'v\), \(uv\), and \(vv'\) would all have the
same color. This contradicts the choice of the matching edges.

{Let \(yz\in E(G)\) with \(y\in V(H)\) and \(z\in Z\). Its color
differs from the two matching colors. Appending a two-edge path on
\(Z\) that starts at \(z\) and uses both matching colors gives a
rainbow \(P_4\). All three colors of this path have their}
representatives outside \(H-\{y\}\). Thus any \(k-1\) disjoint copies
of \(P_4\) in \(H-\{y\}\) would complete a rainbow \(kP_4\). We have
proved, for every choice of \(F\) in Case~2, that
\begin{equation}\label{eq:pure-neighbor}
	e_G(\{y\},Z)>0
	\quad\Longrightarrow\quad
	H-\{y\}\text{ is }(k-1)P_4\text{-free}.
\end{equation}
In particular, \(e_G(U,Z)=0\), since deleting a vertex of \(U\)
leaves all \(k-1\) paths on \(W\).

We also have \(e(G[U])=0\). Indeed, suppose that \(G[U]\) contains
an edge. Together with the two matching edges on \(Z\), this gives
three vertex-disjoint edges of distinct colors outside \(W\).
Keeping the paths on \(W\), we may choose any two of these edges
as the matching edges of \(F\). By the hypothesis of Case~2, the
four endpoints of each such pair use only the colors of that pair.
Thus exactly three colors occur on the six endpoints. By
\cite[Proposition~3.2]{small}, these vertices contain a rainbow
\(P_4\). Its colors are represented outside \(W\), so it can be
combined with the \(k-1\) paths on \(W\) to form a rainbow
\(kP_4\), a contradiction.

If \(e_G(U,W)=0\), then \eqref{eq:pure-incidence} gives
\[
e(G)=e(G[W])+e_G(W,Z)+2
\le\binom{4k-4}{2}+8(k-1)+2
=\binom{4k-2}{2}+1,
\]
a contradiction. This also settles \(n=4k\), when \(U\) is empty.
We may therefore fix an edge \(xy\in E(G)\) with \(x\in U\)
and \(y\in W\).

{We next show that \(e_G(W,Z)>0\). Suppose that \(e_G(W,Z)=0\).
Since \(e_G(U,Z)=0\), we have \(e(G)=e(H)+2\).}
Choose \(z\in Z\) so that both matching colors occur on
\(Z\setminus\{z\}\). Indeed, if every
triangle on \(Z\) were monochromatic, then all edges on \(Z\)
would have the same color, since any two of these triangles share
an edge.

If \(xz\) has one of the two matching colors, choose an edge of
the other color on \(Z\setminus\{z\}\). This edge and \(xz\)
are disjoint. Use them as the two matching edges, keep all paths
on \(W\), and replace only the representatives of the two matching
colors in \(G\). The resulting representative graph still contains
\(xy\), since its color differs from both matching colors. Now
\(x\) is a matching endpoint and \(y\in W\). Thus at least one
edge joins the new matching endpoints to \(W\), contradicting the
maximal choice of \(e_G(W,Z)=0\).

If \(xz\) has a third color \(\gamma\), extend \(xz\) by a two-edge
path on \(Z\) starting at \(z\) and using both matching colors.
The resulting \(P_4\) is rainbow. In \(H\), delete the edges
incident with \(x\) and the representative of \(\gamma\), if
present. The resulting graph on \(n-4\) vertices is
\((k-1)P_4\)-free. Indeed, \(x\) is isolated, and any \(k-1\) disjoint
paths in this graph would complete a rainbow \(kP_4\) with the
path through \(x\). Since \(d_H(x)\le n-5\), we obtain
\[
\begin{aligned}
 e(G)=e(H)+2&\le\ex(n-4,(k-1)P_4)+(n-5)+1+2\\
 &=\ex(n-4,(k-1)P_4)+n-2.
\end{aligned}
\]
This is smaller than \(\ex(n-4,(k-1)P_4)+n+4k-3\), which was
shown in Case~1 to be at most the bound in \eqref{eq:pure-target}.
This contradiction proves that \(e_G(W,Z)>0\).

Consider a path \(P=w_1w_2w_3w_4\) of \(F\). If \(x\in U\) is
adjacent to \(w_2\) or \(w_4\), then \(x\) and the path
\(w_2w_3w_4\) form a \(P_4\), so \(x\) can replace \(w_1\).
Similarly, if \(x\) is adjacent to \(w_1\) or \(w_3\), then
\(x\) can replace \(w_4\). Whenever an endpoint \(w\) can be
replaced in this way, \(H-\{w\}\) contains \(k-1\) disjoint
copies of \(P_4\). By \eqref{eq:pure-neighbor}, \(w\) has no neighbor in \(Z\).

We therefore obtain
\begin{equation}\label{eq:six-edges}
	e_G(V(P),U)>0\quad\Longrightarrow\quad e_G(V(P),Z)\le6.
\end{equation}
To see this, suppose first that both \(\{w_1,w_2\}\) and
\(\{w_3,w_4\}\) have neighbors in \(Z\). By
Lemma~\ref{lem:incidence}, all these neighbors lie in a single
matching pair. Since at least one endpoint of \(P\) can be
replaced and has no neighbor in \(Z\), at most three vertices
of \(P\) meet that pair. Hence \(e_G(V(P),Z)\le3\cdot2=6\).
If one of the two sets has no neighbor in \(Z\), the same lemma
gives \(e_G(V(P),Z)\le2\cdot2+2=6\).

For any vertex \(y\in W\) with a neighbor in \(Z\), we can now bound
\(e(G)\) by deleting \(y\) from \(H\). Since \(H-\{y\}\) is \((k-1)P_4\)-free and has \(n-5\)
vertices,
\[
e(H)=e(H-\{y\})+d_H(y)
\le\ex(n-5,(k-1)P_4)+d_H(y).
\]
Using \(e_G(U,Z)=0\) and \(e(G[Z])=2\), we obtain
\begin{equation}\label{eq:pure-delete-vertex}
	e(G)\le\ex(n-5,(k-1)P_4)+d_H(y)+e_G(W,Z)+2.
\end{equation}
Since \(n>4k\), we have \(n-5\ge4(k-1)\). Using \eqref{eq:paths}, we obtain
\begin{equation}\label{eq:pure-path-bound}
	\ex(n-5,(k-1)P_4)\le
	\begin{cases}
		\displaystyle \binom{4k-5}{2}+n-4k,
		& n\le5k-1,\\[5pt]
		\displaystyle (2k-3)(n-k-4),
		& n\ge5k.
	\end{cases}
\end{equation}

Let \(h\) be the number of \(P_4\) components \(P\) of \(F\) for which
\(e_G(V(P),Z)\ge7\). By \eqref{eq:six-edges}, none of these \(h\)
paths has a neighbor in \(U\). By
Lemma~\ref{lem:incidence}, each sends at most eight edges to
\(Z\), and each of the remaining paths sends at most six. Hence
\[
e_G(W,Z)\le 8h+6(k-1-h)=6(k-1)+2h.
\]
We consider two cases according to the size of \(2h\) relative to \(|U|\).

\smallskip
\noindent\textbf{Subcase 2.1.} \(2h\le |U|\).

We choose \(y\in W\) with a neighbor in \(Z\) so that
\(d_H(y)\le n-5-2h\). If \(h=0\), any such vertex works, since
\(e_G(W,Z)>0\) and \(|V(H)|=n-4\). If \(h>0\), {choose a vertex \(y\) with a neighbor in \(Z\) on one of the \(h\) paths.} Such a \(y\) has no neighbor in \(U\), so
\[
d_H(y)\le |W|-1=4k-5=n-5-|U|\le n-5-2h.
\]
Substituting the bounds on \(d_H(y)\) and \(e_G(W,Z)\) into
\eqref{eq:pure-delete-vertex} gives
\[
\begin{aligned}
	e(G)&\le\ex(n-5,(k-1)P_4)+(n-5-2h)+6(k-1)+2h+2\\
	&=\ex(n-5,(k-1)P_4)+n+6k-9.
\end{aligned}
\]
If \(n\le5k-1\), the first line of \eqref{eq:pure-path-bound} gives
\[
e(G)\le\binom{4k-5}{2}+2n+2k-9
=\binom{4k-2}{2}+1-2(5k-1-n)
\le\binom{4k-2}{2}+1.
\]
If \(n\ge5k\), the second line gives
\[
e(G)\le(2k-3)(n-k-4)+n+6k-9
=(2k-2)n-\binom{2k-1}{2}+1-(2k-3).
\]
In either range, \(e(G)\) is at most the bound in
\eqref{eq:pure-target}, a contradiction.

\smallskip
\noindent\textbf{Subcase 2.2.} \(2h>|U|\).

Let \(D\) be the union of the vertex sets of the \(h\) paths that
send at least seven edges to \(Z\). Then \(|D|=4h>2|U|\), and
\eqref{eq:six-edges} gives \(e_G(U,D)=0\).

\begin{claim}\label{cl:pure-missing-edges}
	The number of edges from \(U\) to \(W\) is at most the number of
	missing edges inside \(W\). Equivalently,
	\[
	e_G(U,W)\le\binom{4k-4}{2}-e(G[W]).
	\]
\end{claim}

\begin{proof}
{Define a set \(R\) of endpoints as follows. For each path} \(Q=w_1w_2w_3w_4\) of \(F\), put \(w_1\) in \(R\)
	if \(w_2\) or \(w_4\) has a neighbor in \(U\), and put \(w_4\) in
	\(R\) if \(w_1\) or \(w_3\) has a neighbor in \(U\). Thus each
	endpoint in \(R\) can be replaced on its path by a vertex of \(U\).
	Moreover, the two pairs \(\{w_2,w_4\}\) and \(\{w_1,w_3\}\)
	partition \(V(Q)\). Each pair that has a neighbor in \(U\)
	contributes one endpoint to \(R\) and receives at most \(2|U|\)
	edges from \(U\). Summing over the paths gives
	\[
	e_G(U,W)\le 2|U|\,|R|.
	\]
	
	We now show that every edge between \(R\) and \(D\) is missing.
	Suppose, to the contrary, that \(wd\in E(G)\) with \(w\in R\)
	and \(d\in D\). Let \(Q\) and \(P\) be the paths of \(F\)
	containing \(w\) and \(d\), respectively. The path \(Q\) has a
	neighbor in \(U\), whereas \(P\) has none, since \(V(P)\subseteq D\)
	and \(e_G(U,D)=0\). Thus \(P\) and \(Q\) are distinct components
	of \(F\), so \(V(P)\cap V(Q)=\varnothing\).
	
	Replace \(w\) on \(Q\) by a vertex of \(U\). This leaves \(w\)
	outside the forest and leaves \(P\) unchanged. Write
	\(P=p_1p_2p_3p_4\), choosing the order so that
	\(d\in\{p_1,p_2\}\). Since at least seven edges join \(P\) to
	\(Z\), Lemma~\ref{lem:incidence} implies that both end edges of
	\(P\) have neighbors in the same matching pair \(\{a,b\}\).
	Take \(p_1p_2\) as a new matching edge and join \(p_3p_4\) to
	\(ab\) by an edge of \(G\) to form a new \(P_4\). These two
	components partition \(V(P)\cup\{a,b\}\), so neither intersects
	the modified path \(Q\) or any remaining component.
	
	The resulting forest is again a copy of \((k-1)P_4\cup2P_2\),
	but now \(w\) lies outside it and \(d\) is a matching endpoint.
	The edge \(wd\) contradicts the fact proved in Case~2 that no
	outside vertex has a neighbor among the matching endpoints.
	
	Finally, \(R\cap D=\varnothing\), since every path with an
	endpoint in \(R\) has a neighbor in \(U\), while none of the
	paths in \(D\) does. Hence each of the \(|R||D|\) pairs joining
	\(R\) to \(D\) gives a distinct missing edge inside \(W\).
	Using \(|D|=4h>2|U|\), we obtain
	\[
	e_G(U,W)\le 2|U|\,|R|
	\le |R||D|
	\le \binom{4k-4}{2}-e(G[W]),
	\]
	as claimed.
\end{proof}

Finally, \(e(G[U])=e_G(U,Z)=0\). By Claim~\ref{cl:pure-missing-edges}
and \eqref{eq:pure-incidence},
\[
\begin{aligned}
	e(G)
	&=e(G[W])+e_G(U,W)+e_G(W,Z)+2\\
	&\le\binom{4k-4}{2}+8(k-1)+2
	=\binom{4k-2}{2}+1.
\end{aligned}
\]
This contradicts the choice of \(G\) and {completes the proof of the upper bound} for every \(n\ge4k\).

\section*{{Declaration of generative AI and AI-assisted technologies in the manuscript preparation process}}
{The authors used AI tools, including ChatGPT (OpenAI), to assist with proof development and language editing.} The research ideas and overall proof strategy originated with
the authors. The authors reviewed and revised all AI-assisted content
and take full responsibility for the final manuscript.

\medskip
\section*{Declaration of competing interest}
The authors declare no conflict of interest.

\medskip
\section*{Data availability}
{Data sharing is not applicable to this theoretical study.}

\section*{Author contributions}
Both authors contributed equally to this work.

\end{document}